\documentclass[11pt]{article}
\usepackage[margin=1in]{geometry}
\usepackage{amsmath,amssymb,amsthm}
\newtheorem{theorem}{Theorem}
\newtheorem{lemma}[theorem]{Lemma}
\newtheorem{corollary}[theorem]{Corollary}
\usepackage[hidelinks]{hyperref}
\newcommand{\ip}[2]{\langle #1,#2\rangle}
\newcommand{\norm}[1]{\lVert #1\rVert}
\DeclareMathOperator{\prox}{prox}
\DeclareMathOperator{\dom}{dom}
\newcommand{\EE}{\mathcal E}
\newcommand{\hs}{h_\star}
\allowdisplaybreaks[1]
\begin{document}
\title{Sharp Last-Iterate Objective Bounds for Douglas--Rachford Splitting}
\hypersetup{pdfauthor={Kang Liu and Jianchen Hu}}

\hypersetup{pdfauthor={Kang Liu and Jianchen Hu}}

\author{%
  Kang Liu\thanks{School of Future Technology, Xi'an Jiaotong University,
  Xi'an, China, and A*STAR Centre for Frontier AI Research, Singapore.
  Email: \href{mailto:kanyo@foxmail.com}{\texttt{kanyo@foxmail.com}}.}%
  \and
  Jianchen Hu\thanks{School of Future Technology and School of Automation
  Science and Engineering, Xi'an Jiaotong University, Xi'an, China.
  Email: \href{mailto:horace89@xjtu.edu.cn}{\texttt{horace89@xjtu.edu.cn}}.}%
}
\date{}
\date{}
\maketitle

\begin{abstract}
We determine the exact worst-case objective error at the last proximal point of Douglas--Rachford splitting for the sum of a smooth convex function and a proper closed convex function. Let $\gamma$ be the stepsize, $L$ a Lipschitz bound on the gradient of the smooth term, and $R$ the initial distance to the fixed state associated with a minimizer. After $N$ iterations the sharp bound is $R^2/(4\gamma N)$ whenever $0<\gamma L\le 2\sqrt{2}-1$. This is the largest stepsize range common to all $N$. Above the threshold a two-dimensional example violates the bound in one step, while for every $N\ge2$ the same bound holds on a larger interval extending beyond $\gamma L=2$. For $N\ge2$ equality forces the proximal points to advance along one line in equal increments, with the states following a translate of that line. The proof compares the last objective value with that at an arbitrary point. Moving the comparison point towards each successive proximal output yields an induction in $N$, an exact bound for a class of varying relaxation parameters, and a bound for additive errors in the state updates.
\par\smallskip\noindent\textbf{Keywords.} Douglas--Rachford splitting, Convex composite optimization, Last-iterate convergence, Worst-case analysis, Relaxation
\par\smallskip\noindent\textbf{Mathematics Subject Classification.} 90C25, 49M27, 65K05
\end{abstract}

\section{Introduction}
Consider minimizing $F=f+g$ on $\mathbb R^d$. The function $f$ is convex with $L$-Lipschitz gradient for some $L>0$. The function $g$ is proper, closed and convex and may take the value $+\infty$. Given an initial state $w_1\in\mathbb R^d$ and a stepsize $\gamma>0$, Douglas--Rachford splitting (DRS) generates
\begin{equation}\label{eq:alg}
 x_i=\prox_{\gamma f}(w_i),~~ y_i=\prox_{\gamma g}(2x_i-w_i),
 ~~ w_{i+1}=w_i+y_i-x_i .
\end{equation}
Here $\prox_{\gamma g}(v)$ is the unique minimizer of $g(u)+\norm{u-v}^2/(2\gamma)$ over $u\in\mathbb R^d$, and likewise for $f$. The second point $y_i$ always lies in $\dom g=\{u:g(u)<+\infty\}$. For instance, if $g$ imposes a convex constraint, $y_i$ is feasible even when the state $w_i$ is outside the feasible set. We ask how large $F(y_N)-F(x_*)$ can be after a prescribed number $N$ of iterations, where $x_*$ is a minimizer.

The classical operator interpretation of DRS explains how the update in \eqref{eq:alg} leads to a solution \cite{EB,LM}. The state displacement $w_{i+1}-w_i$ measures the disagreement between the two proximal points. For the objective at the last point itself, Davis and Yin \cite[Theorem~3.2]{DY} proved $F(y_N)-F(x_*)\le\norm{x_1-x_*}^2/(2\gamma N)$ when $\gamma L<\kappa$, where $\kappa\simeq1.247$ is the positive root of $\kappa^3+\kappa^2-2\kappa-1=0$. Their radius is measured at the first proximal point $x_1$. We measure the initial distance in the variable advanced by the algorithm. The state corresponding to $x_*$ is $w_*=x_*+\gamma\nabla f(x_*)$. Indeed, the optimality condition $-\nabla f(x_*)\in\partial g(x_*)$ ensures that both proximal evaluations from $w_*$ return $x_*$. Here $\partial g$ is the convex subdifferential.

When $f=0$, the state and its first proximal point coincide, and DRS reduces to the proximal point algorithm. Writing $R=\norm{w_1-w_*}$, its sharp objective bound is $R^2/(4\gamma N)$, with equality on a multiple of the absolute value \cite[Theorem~4.1]{THG}. Since this example belongs to the composite class for every $L>0$, the same expression is a lower bound on the worst-case error of DRS. The question is whether the reflection $2x_i-w_i$ induced by a smooth first term can produce a larger error.

The answer depends on the number of iterations. The bound $R^2/(4\gamma N)$ holds at all horizons precisely when $0<\gamma L\le2\sqrt2-1$. Above this threshold a quadratic function and a line constraint in the plane violate the bound in one step. For every $N\ge2$, the same bound remains sharp throughout $0<\gamma L\le15/7$. Equality in this range forces the proximal points to advance in equal increments along a line through $x_*$. The largest stepsize valid for all $N\ge2$ remains open.

For constant relaxation $\lambda$ in the update $w_{i+1}=w_i+\lambda(y_i-x_i)$, Abbaszadehpeivasti and Zamani \cite[Section~5]{AZ} conjectured the bound $R^2/\{4\gamma[1+(N-1)\lambda]\}$ for $0<\gamma L<2\sqrt2-1$ and $0<\lambda<\varphi$, where $\varphi=(1+\sqrt5)/2$. We prove the standard case $\lambda=1$, include the stepsize endpoint and show that this endpoint is necessary for a bound valid at all horizons. Section~\ref{sec:relaxed} proves the conjectured formula on a subinterval of constant relaxations and allows the relaxation to vary from step to step.

The proof estimates $F(y_N)-F(z)$ for every $z\in\dom g$. With one fewer iteration remaining, we can move $z$ towards the current output. Affine examples determine the fraction of this segment to traverse, and smooth convex interpolation \cite{interp} proves that the same choice works for general $f,g$. Varying comparison points have also yielded sharp last-iterate bounds for subgradient methods \cite{ZG}. Here each point $z$ is paired with its state $z+\gamma\nabla f(z)$. The comparison also quantifies the effect of individual update errors and gives an $o(1/N)$ last-output objective error on each fixed Hilbert-space instance with a minimizer when $0<\gamma L\le15/7$.

\section{The sharp last-iterate bound}\label{sec:bound}
Write $h=\gamma L$, $\hs=2\sqrt2-1$, and $U(z)=z+\gamma\nabla f(z)$. Thus $U(z)$ is the unique input for which the first proximal map returns $z$. At a minimizer $x_*$ we have $U(x_*)=w_*$.
\begin{theorem}\label{thm}
For the iterates of \eqref{eq:alg} and any $z\in\dom g$,
\begin{equation}\label{eq:rate}
 F(y_N)-F(z)\le\frac{\norm{w_1-U(z)}^2}{4\gamma N}
\end{equation}
whenever $N\ge1$ and $0<h\le\hs$, or $N\ge2$ and $0<h\le15/7$.
For each such $h,N$ and each $R>0$, a one-dimensional instance attains equality with $z=x_*$ and $\norm{w_1-U(x_*)}=R$.
For every $h>\hs$, a two-dimensional instance violates \eqref{eq:rate} at $N=1$.
\end{theorem}
For $0<h\le15/7$, \eqref{eq:rate} gives $\limsup_N F(y_N)\le F(z)$ for every fixed $z\in\dom g$. Taking the infimum over $z$ yields $F(y_N)\to\inf F$ even if the infimum is unattained.

For $t>0$ define
$\EE_t(w,z)=F(z)+\norm{w-U(z)}^2/(4\gamma t)$. Consider two iterations with $0<h\le\hs$. In the proof we choose $z_2=z+(y_1-z)/3$ after the first step and establish
\[
 F(y_2)\le\EE_1(w_2,z_2)\le\EE_2(w_1,z).
\]
The first inequality compares the second output with $z_2$. The second relates this bound to the initial state and the original comparison point $z$. For $\hs<h\le15/7$, Appendix~\ref{app:two} supplies a direct estimate for the final two steps.

\subsection{Comparison over one iteration}\label{sec:local}

We first put a single step in coordinates adapted to its comparison point.
Fix $z\in\dom g$ and put $s=\nabla f(z)$. In coordinates centered at $z$, use the functions
\[
 \widetilde f(v)=\gamma\bigl(f(z+v)-f(z)-\ip{s}{v}\bigr),~~
 \widetilde g(v)=\gamma\bigl(g(z+v)-g(z)+\ip{s}{v}\bigr).
\]
The proximal optimality conditions for the original step are
\[
 w-x=\gamma\nabla f(x),~~ 2x-w-y\in\gamma\partial g(y).
\]
They give the same two conditions with stepsize one for the translated state
$w-U(z)$ and outputs $x-z,y-z$. For example,
$(w-U(z))-(x-z)=\gamma(\nabla f(x)-s)=\nabla\widetilde f(x-z)$.
The state update also commutes with translation, since its increment $y-x$ is unchanged. The two affine terms in $\widetilde f+\widetilde g$ cancel, so the objective at $v$ becomes $\gamma(F(z+v)-F(z))$. We can therefore establish each local comparison with $\gamma=1$, $z=0$, $f(0)=g(0)=0$ and $\nabla f(0)=0$. The normalized state associated with a new comparison point $v$ is $v+\nabla\widetilde f(v)=U(z+v)-U(z)$. In these coordinates $\nabla f$ is $h$-Lipschitz. We drop the tildes when working in the translated variables. Throughout a normalized step we write
\[
 a=\nabla f(x),~~ p=x-y,~~ b=p-a\in\partial g(y).
\]
The input and the next state are then $w=x+a$ and $w^+=y+a$.

\begin{lemma}[The last step]\label{base}
If $0<h\le\hs$, a single DRS step with output $y$ satisfies
$F(y)\le F(z)+\norm{w-U(z)}^2/(4\gamma)$ for every $z\in\dom g$.
\end{lemma}
\begin{proof}
Work in the normalized coordinates. For $v,r\in\mathbb R^d$ and any Lipschitz bound $H\ge h$, define
\begin{equation}\label{eq:interp}
 I_H(v,r)=f(v)-f(r)-\ip{\nabla f(r)}{v-r}
             -\frac{\norm{\nabla f(v)-\nabla f(r)}^2}{2H}.
\end{equation}
Write $I=I_h$. To see that $I_H(v,r)\ge0$, apply the smoothness upper bound to one gradient step of length $1/H$ from $v$ on the function
$\phi(\cdot)=f(\cdot)-\ip{\nabla f(r)}{\cdot}$. Since $r$ minimizes $\phi$, we get
$\phi(r)\le\phi(v)-\norm{\nabla\phi(v)}^2/(2H)$.
Also $I_g(0,y):=\ip{b}{y}-g(y)\ge0$ by the subgradient inequality at $y$.

Put $c=\nabla f(y)$. To isolate $F(y)$, choose weights that cancel $f(x)$ and leave $-F(y)$ in the sum. Take
\[
 S=\tfrac12 I(x,y)+\tfrac12 I(x,0)+I(0,x)
       +\tfrac12 I(0,y)+I_g(0,y).
\]
Collecting the remaining terms gives
\begin{align*}
 F(y)+S={}&\ip{a}{x}+\ip{b}{y}+\tfrac12\ip{c}{y-p}\\
 &-\frac{1}{4h}\bigl(\norm{a-c}^2+3\norm{a}^2+\norm{c}^2\bigr).
\end{align*}
Here $\ip{a}{x}+\ip{b}{y}=\ip{p}{a+y}=\ip{p}{w-p}$ and $y-p=w-a-2p$.
Thus, in $\norm{w}^2/4-F(y)-S$, the terms containing $p$ complete to
$\norm{p+(c-w)/2}^2$. The remaining terms are
$\norm{a}^2/h+(h-1)\ip{a}{c}/(2h)+(2-h)\norm{c}^2/(4h)$.
Completing the square in $a$ now gives
\begin{align*}
 \frac{\norm{w}^2}{4}-F(y)={}&S+
 \left\|p+\frac{c-w}{2}\right\|^2+
 \frac{1}{h}\left\|a+\frac{h-1}{4}c\right\|^2
 +\frac{8-(1+h)^2}{16h}\norm{c}^2.
\end{align*}
Only the last coefficient can change sign, and it is nonnegative exactly when $0<h\le\hs$.
\end{proof}

\subsection{Moving the comparison point}
Lemma~\ref{base} gives $F(y)\le\EE_1(w,z)$. With $t$ iterations remaining after the current step, we seek a point $z^+$ on $[z,y]$ such that
$\EE_t(w^+,z^+)\le\EE_{t+1}(w,z)$.
The affine case determines where on the segment to place $z^+$. In the normalized coordinates, take $f=0$ and $g(v)=\ip{p}{v}$, so that $w=p+y$ and $w^+=y$. Write $z^+=\theta y$ and $k=t/(t+1)$. Then
\[
 4t[\EE_{t+1}(w,0)-\EE_t(w^+,\theta y)]
 =k\norm{p+y}^2-4t\theta\ip{p}{y}-(1-\theta)^2\norm{y}^2 .
\]
Even in one dimension, $p$ and $y$ can be chosen independently. Completing the square in $p$ gives
\[
 k\left\|p+\bigl(1-2(t+1)\theta\bigr)y\right\|^2
       -\bigl((2t+1)\theta-1\bigr)^2\norm{y}^2 .
\]
Nonnegativity for every $p,y$ forces $\theta=1/(2t+1)$. The next lemma establishes the comparison at this fraction for general $f,g$.

\begin{lemma}[One-step comparison]\label{trans}
Given $t\ge1$, a DRS step $w\mapsto w^+$ with output $y$, and $z\in\dom g$, set
\begin{equation}\label{eq:trial}
 z^+=z+\frac{y-z}{2t+1}.
\end{equation}
Then $\EE_t(w^+,z^+)\le\EE_{t+1}(w,z)$ whenever $0<h\le\hs$. This inequality also holds when $t\ge2$ and $0<h\le15/7$.
\end{lemma}
\begin{proof}
Normalize at $z$ and set $J=2t$, $k=J/(J+2)$, and $u=y/(J+1)$, the new comparison point in these coordinates. Write $c=\nabla f(u)$ and $d=a-c$. Convexity of $g$ on $[0,y]$ and the support inequality at $y$ give
\[
 g(u)\le \frac{g(y)}{J+1}\le\ip{b}{u}.
\]
In the difference of the two bounds, use $w=x+a$ and $w^+-U(u)=Ju+d$ to obtain
\[
 2J[\EE_{t+1}(w,0)-\EE_t(w^+,u)]
 \ge k\norm{x+a}^2-2J[f(u)+\ip{b}{u}]-\norm{Ju+d}^2 .
\]
To collect the terms in $u$, substitute $b=x-(J+1)u-a$. The terms involving only $x,u$ sum to
$k\norm{x}^2-2J\ip{x}{u}+J(J+2)\norm{u}^2=k\norm{x-(J+2)u}^2$.
Writing $v=x-(J+2)u$, the right-hand side therefore becomes
\[
 D=k\norm{v}^2+k\bigl(2\ip{x}{a}+\norm{a}^2\bigr)
       +2J\bigl(\ip{u}{c}-f(u)\bigr)-\norm{d}^2 .
\]

At $0,u,x$, smooth interpolation gives three nonnegative quantities
\begin{align*}
 S_1&=\ip{u}{c}-f(u)-\norm{c}^2/(2h)=I(0,u),\\
 S_2&=\ip{u}{c}-\norm{c}^2/h=I(0,u)+I(u,0),\\
 S_3&=\ip{x-u}{d}-\norm{d}^2/h=I(x,u)+I(u,x).
\end{align*}
To see which weights to use, replace $x$ by $v+(J+2)u$ and $a$ by $c+d$ in $D$. The terms containing $u$ or $f(u)$ are
$4J\ip{u}{c}-2J f(u)+2J\ip{u}{d}$. The first two cancel on subtracting $2J(S_1+S_2)$. Since $x-u=v+(J+1)u$, subtracting $2J S_3/(J+1)$ cancels the third.

In the remaining quadratic form the coefficient of $\norm{v}^2$ is $k$ and the term linear in $v$ is $2k\ip{v}{c-d/(J+1)}$. After completing the $v$-square, the terms involving $c$ are $3J\norm{c}^2/h+2J\ip{c}{d}/(J+1)$. Completing the $c$-square gives
\begin{align}
 D={}&2J(S_1+S_2)+\frac{2J}{J+1}S_3
      + k\left\|v+c-\frac{d}{J+1}\right\|^2\notag\\
 &+\frac{3J}{h}\left\|c+\frac{h}{3(J+1)}d\right\|^2
      +\frac{6J(J+1)-(6J+3)h-Jh^2}{3h(J+1)^2}\norm{d}^2.\label{eq:squares}
\end{align}
It remains to check the last coefficient. Dividing its numerator by $J$ gives
$6(J+1)-h^2-(6+3/J)h$, which increases in $J$ and decreases in $h$.
At $J=2$, $h=\hs$ the numerator itself equals $11(3-2\sqrt2)>0$.
At $J=4$, $h=15/7$ it equals $2145/49>0$.
These endpoint checks give the two ranges in the statement, with strict positivity of the last coefficient in both.
\end{proof}

\subsection{Proof of Theorem~\ref{thm} and the equality cases}\label{sec:sharp}
\begin{proof}
First suppose $h\le\hs$. Let $z_1=z$. At step $i<N$ there will be $N-i$ iterations left after the update, so choose
\[
 z_{i+1}=z_i+\frac{y_i-z_i}{2(N-i)+1}.
\]
Each $z_{i+1}$ lies in $\dom g$ by convexity. Lemma~\ref{trans} gives
$\EE_{N-i}(w_{i+1},z_{i+1})\le\EE_{N-i+1}(w_i,z_i)$.
Applying these inequalities in order and then using Lemma~\ref{base} at step $N$ gives
\[
 F(y_N)\le \EE_1(w_N,z_N)\le\cdots\le\EE_N(w_1,z).
\]
This is \eqref{eq:rate}. For $\hs<h\le15/7$ and $N\ge2$, stop the recurrence when two iterations remain. Appendix~\ref{app:two} gives $F(y_N)\le\EE_2(w_{N-1},z_{N-1})$ directly. Every preceding application of Lemma~\ref{trans} then has $t=N-i\ge2$, as required. This also covers $N=2$, when only the two-step estimate is used.

To attain the bound, take $f=0$, $g(s)=R|s|/(2\gamma N)$, $w_1=R$ and $x_*=0$ on the real line \cite[Theorem~4.1]{THG}. On the positive iterates the proximal map subtracts $R/(2N)$. Hence $x_i=w_i$, $w_{i+1}=y_i=w_i-R/(2N)$, and $y_N=R/2$. It follows that $F(y_N)-F(0)=R^2/(4\gamma N)$.

It remains to show how a smooth first term can increase the one-step error. Take $\gamma=1$, fix $h>\hs$, and let $h'=\min\{h,2\}$. In $\mathbb R^2$ choose unit vectors $v,e$ and set
\[
 f(u)=\tfrac12 h'\ip{v}{u}^2,~~ g=\iota_{\operatorname{span}(e)},
\]
where $\iota_S$ is zero on $S$ and $+\infty$ elsewhere. The origin is a minimizer and $U(0)=0$. The first proximal map divides the component along $v$ by $1+h'$ and preserves its orthogonal component. The reflection is therefore the symmetric matrix $T=I-2h'vv^\top/(1+h')$, where $I$ is the identity. The second proximal map projects onto the line spanned by $e$, giving $y_1=e\ip{Te}{w_1}$.

Put $s=\ip{v}{e}^2$. Over all inputs of norm one, the largest objective is attained at $w_1=Te/\norm{Te}$ whenever $Te\ne0$. Since $\norm{Te}^2=1-4h's/(1+h')^2$, this objective is
\[
 \tfrac12 h's\,\norm{Te}^2
 =\tfrac12 h's\left(1-\frac{4h'}{(1+h')^2}s\right).
\]
The maximum over $0\le s\le1$ occurs at $s=(1+h')^2/(8h')$, which lies in $(0,1)$ for $\hs\le h'\le2$. At this angle $\norm{Te}^2=1/2$ and $F(y_1)=(1+h')^2/32$. This exceeds $1/4$ precisely when $h'>2\sqrt{2}-1$, as required. At the threshold the same example attains equality with two oblique directions. The example also works with $g$ equal to the distance to the line. At unit stepsize, the proximal map preserves the component along $e$ and reduces the length of the orthogonal component by one, down to zero. Since both eigenvalues of $T$ have modulus at most one, $\norm{Tw_1}\le1$ and the proximal output is again the projection.
\end{proof}

\begin{corollary}[Trajectories attaining equality]\label{cor:geometry}
Let $N\ge2$ and $0<h\le15/7$. If \eqref{eq:rate} holds with equality at a minimizer $x_*$, put $p=(w_1-U(x_*))/(2N)$. Then for $1\le i\le N$,
\[
 w_i-U(x_*)=x_i-x_*=(2N-i+1)p,~~ y_i-x_*=(2N-i)p .
\]
\end{corollary}
\begin{proof}
Normalize at $x_*$ as in Section~\ref{sec:local}, so $w_1=2Np$. We first determine $x_1$, $y_1$, and a subgradient of $g$ at $y_1$. For $N\ge3$, equality in the final bound forces equality in the first comparison, with $t=N-1$. The last coefficient in \eqref{eq:squares} is strictly positive. Thus $d=0$, and the two preceding squares then give $c=0$ and $v=0$. In the notation of Lemma~\ref{trans}, $a=c+d=0$ and $x_1=(2t+2)u=w_1$. Hence $u=p$, $y_1=(2N-1)p$, and $b=x_1-y_1-a=p\in\partial g(y_1)$. Equality in $g(u)\le g(y_1)/(2t+1)\le\ip{b}{u}$ further gives $g(y_1)=\ip{p}{y_1}$.

For $N=2$, equality in the two-step certificate of Appendix~\ref{app:two} forces $a_1=a_2=0$ and $W=d=0$. Hence $w_1=4p_2$ and $p_1=p_2$. Consequently $x_1=w_1=4p$, $y_1=3p$, and $b_1=p$. The term $I^g_{01}$ in the same identity has positive weight, so it vanishes as well. This is exactly $g(y_1)=\ip{p}{y_1}$.

In both cases $\nabla f(0)=\nabla f(x_1)=0$. Convexity makes $f$ minimal throughout $[0,x_1]$, so its gradient vanishes there. The affine function $u\mapsto\ip{p}{u}$ supports $g$ at $y_1$ and agrees with $g$ at the origin. By convexity it agrees with $g$ throughout $[0,y_1]$, and $p$ is a subgradient at every point of that segment. Now start a step at $w_i=(2N-i+1)p$. The first proximal point is $x_i=w_i$ since $\nabla f(w_i)=0$. The candidate $y_i=w_i-p$ lies in $[0,y_1]$ and satisfies $2x_i-w_i-y_i=p\in\partial g(y_i)$. It is therefore the second proximal point, and the next state is $w_{i+1}=y_i$. Induction and translation back to the original coordinates give the assertion.
\end{proof}

\section{Relaxed steps}\label{sec:relaxed}
A relaxation parameter changes the state update in \eqref{eq:alg} to
$w_{i+1}=w_i+\lambda_i(y_i-x_i)$. Both proximal points at iteration $i$ are still computed from $w_i$ by \eqref{eq:alg}. In particular, only the first $N-1$ relaxation parameters can affect $y_N$. For the proximal point algorithm ($f=0$), sharp bounds are known for several relaxation schedules \cite{Wang,Chikhi}. The following result allows a smooth first term and a different relaxation at each step.

\begin{theorem}\label{thm:relaxed}
Let $N\ge1$, $0<h\le\hs$, and $15/16\le\lambda_i\le25/16$ for $1\le i<N$. Set $B_N=1+\sum_{i=1}^{N-1}\lambda_i$. For every $z\in\dom g$,
\[
  F(y_N)-F(z)\le \frac{\norm{w_1-U(z)}^2}{4\gamma B_N}.
\]
For each such schedule and each prescribed initial radius $R>0$, a one-dimensional instance attains equality at a minimizer.
\end{theorem}
The interval has convenient dyadic endpoints where the coefficient tests in Appendix~\ref{app:minors} remain strict. They therefore persist slightly beyond both endpoints, but fail at the next grid points, $14/16$ and $26/16$.

\begin{proof}
A step with relaxation $\lambda$ must pass from weight $t+\lambda$ to weight $t$. Fix $t\ge1$ and normalize at the current comparator as in Section~\ref{sec:local}. Write $J=2t$, $q=J+2\lambda$ and $k=J/q$. To determine the new comparator, take $f=0$, $g$ affine, and try $u=\theta y$. In this case $w=p+y$, $w^+=y+(1-\lambda)p$, and $g(y)=\ip{p}{y}$. The energy difference $2J[\EE_{t+\lambda}(w,0)-\EE_t(w^+,u)]$ is
\[
 k\norm{p+y}^2-2J\theta\ip{p}{y}
     -\norm{(1-\lambda)p+(1-\theta)y}^2.
\]
Writing the expression as $A\norm{p}^2+2B\ip{p}{y}+C\norm{y}^2$ gives $A=k-(1-\lambda)^2$, $B=k-J\theta-(1-\lambda)(1-\theta)$ and $C=k-(1-\theta)^2$. The determinant of the corresponding coefficient matrix simplifies to $AC-B^2=-k[(q-1)\theta-\lambda]^2$. Nonnegativity for all $p,y$ requires $u=\lambda y/(q-1)$. This choice corresponds to $z^+=z+\lambda(y-z)/(q-1)$ in the original coordinates.

We now verify $\EE_t(w^+,z^+)\le\EE_{t+\lambda}(w,z)$ for general $f,g$. Still in normalized coordinates, set $a=\nabla f(x)$, $c=\nabla f(u)$ and $v=x-qu/\lambda$. The identities $y=(q-1)u/\lambda$ and $x=v+qu/\lambda$ give
\[
 b=x-y-a=v+u/\lambda-a,~~
 w^+-u-c=(1-\lambda)v+a-c+Ju/\lambda .
\]
Since $0<\lambda/(q-1)<1$, we have $u\in[0,y]$. Convexity and the support inequality at $y$ give $g(u)\le\ip{b}{u}$. Insert this upper bound into
$2J[\EE_{t+\lambda}(w,0)-\EE_t(w^+,u)]$. On substituting the two identities above and $w=v+a+qu/\lambda$, the terms in $\norm{u}^2$ and $\ip{v}{u}$ cancel. The resulting lower bound is
\[
 k\norm{v+a}^2-\norm{(1-\lambda)v+a-c}^2
       +2J\bigl(\ip{u}{a+c/\lambda}-f(u)\bigr).
\]

In \eqref{eq:interp} we use the rational upper bound $H=11/6>\hs$ to keep the coefficients rational. In the sum $I_H(x,u)+I_H(u,x)$ the linear term is $\ip{x-u}{a-c}$, with $x-u=v+(J+\lambda)u/\lambda$. Its multiplier $r=2J\lambda/(J+\lambda)$ therefore cancels $2J\ip{u}{a}$. The other two multipliers cancel the remaining $\ip{u}{c}$ and $f(u)$ terms. In full, subtract
\[
 r[I_H(x,u)+I_H(u,x)]
   +2J(1+1/\lambda)I_H(0,u)+(2J/\lambda)I_H(u,0).
\]
What remains is the quadratic form
\begin{align*}
 &k\norm{v+a}^2-\norm{(1-\lambda)v+a-c}^2-r\ip{v}{a-c}\\
 &\hspace{4em} +\frac rH\norm{a-c}^2
            +\frac{J(1+2/\lambda)}H\norm c^2 .
\end{align*}
Thus it suffices to prove positivity of its coefficient matrix on $(v,a,c)$. With $D=1-\lambda^2/(J+\lambda)=1-\lambda+r/2$, this matrix is
\begin{equation}\label{eq:relmatrix}
 M=\begin{pmatrix}
 k-(1-\lambda)^2&k-D&D\\
 k-D&k-1+r/H&1-r/H\\
 D&1-r/H&-1+r/H+J(1+2/\lambda)/H
 \end{pmatrix}.
\end{equation}

Appendix~\ref{app:minors} verifies that the three leading principal minors are positive for $J\ge2$ and $15/16\le\lambda\le25/16$. Thus the quadratic form is nonnegative and the local comparison follows.

To iterate, put $t_N=1$ and $t_i=t_{i+1}+\lambda_i$ for $i=N-1,\ldots,1$. Then $t_1=B_N$. Starting with $z_1=z$, apply the local comparison at step $i<N$ with $t=t_{i+1}$, and finish with Lemma~\ref{base} at step $N$. This gives $F(y_N)\le\EE_{B_N}(w_1,z)$. For attainment take $f=0$, $w_1=R>0$ and $g(v)=R|v|/(2\gamma B_N)$. Each proximal output satisfies $y_i=w_i-R/(2B_N)$ and each state decreases by $\lambda_i R/(2B_N)$. Consequently $y_N=R/2$ and equality holds with $z=0$.
\end{proof}

At fixed $N$, schedules in this interval with the same sum have the same worst-case error. For an upper limit on the admissible constant relaxation, take $\gamma=1$, $f=0$, $w_1=1$, and
$g(v)=(v)_++(\lambda-1)(-v)_+/2$ for $\lambda>1$, where $(v)_+=\max\{v,0\}$. The first proximal output is $y_1=0$, so $w_2=1-\lambda$. On the negative half-line $g$ has slope $-(\lambda-1)/2$, giving $y_2=w_2+(\lambda-1)/2=-(\lambda-1)/2$. Hence $F(y_2)=(\lambda-1)^2/4$. It equals $1/[4(1+\lambda)]$ at $\lambda=\varphi$ and exceeds it for $\lambda>\varphi$, since $(\lambda-1)^2(1+\lambda)-1=\lambda(\lambda^2-\lambda-1)$. The example thus excludes every constant $\lambda>\varphi$. Whether the bound holds throughout the conjectured interval $(0,\varphi)$, or at $\varphi$ itself, remains open.

\section{Errors in the state update}\label{sec:errors}
Suppose that both proximal evaluations in \eqref{eq:alg} are exact and that the state update is $w_{i+1}=w_i+y_i-x_i+e_i$, where the error $e_i\in\mathbb R^d$ is arbitrary. The coefficient of $\norm{e_i}$ depends on how many iterations remain after step $i$. To see that each coefficient is sharp, it suffices to start at a fixed state and perturb a single update.

\begin{corollary}\label{cor:errors}
Let $0<h\le\hs$, $N\ge1$, and let $x_*$ be a minimizer, with $F_*=F(x_*)$ and $R=\norm{w_1-U(x_*)}$. Then
\[
 \sqrt{F(y_N)-F_*}\le
 \frac{1}{2\sqrt\gamma}
 \left(\frac{R}{\sqrt N}
       +\sum_{i=1}^{N-1}\frac{\norm{e_i}}{\sqrt{N-i}}\right).
\]
For each $1\le i<N$, a one-dimensional instance attains equality with $w_1=U(x_*)$ and $e_i$ as the only nonzero error.
\end{corollary}
\begin{proof}
Let $\Phi_t(w,z)=\sqrt{\EE_t(w,z)-F_*}$. This is the Euclidean norm of the pair
\[
 \left(\sqrt{F(z)-F_*},\,\frac{w-U(z)}{2\sqrt{\gamma t}}\right).
\]
Thus $\Phi_t(w+e,z)\le\Phi_t(w,z)+\norm{e}/(2\sqrt{\gamma t})$ by the triangle inequality. Start at $z_1=x_*$ and choose $z_{i+1}$ by \eqref{eq:trial} with $t=N-i$. Applying Lemma~\ref{trans} before adding $e_i$ gives
\[
 \Phi_{N-i}(w_{i+1},z_{i+1})
 \le \Phi_{N-i+1}(w_i,z_i)+\frac{\norm{e_i}}{2\sqrt{\gamma(N-i)}} .
\]
Summing over $i=1,\ldots,N-1$ bounds $\Phi_1(w_N,z_N)$ in terms of $\Phi_N(w_1,x_*)=R/(2\sqrt{\gamma N})$. Lemma~\ref{base} gives $\sqrt{F(y_N)-F_*}\le\Phi_1(w_N,z_N)$.

For sharpness, fix $i<N$, start at $w_1=x_*=0$ on the real line, and take $f=0$, $g(v)=\varepsilon|v|/[2\gamma(N-i)]$ with $\varepsilon>0$. Set $e_i=\varepsilon$ and all other errors to zero. The first $i$ proximal outputs are zero. The remaining $N-i$ steps start at $w_{i+1}=\varepsilon$, so the scalar equality example in Theorem~\ref{thm} gives $F(y_N)-F_*=\varepsilon^2/[4\gamma(N-i)]$.
\end{proof}

\section{An instancewise rate in Hilbert space}\label{sec:hilbert}
The upper bound in Theorem~\ref{thm} also applies in a real Hilbert space. For a finite trajectory and a comparator $z$, restrict both functions to the finite-dimensional span of the initial state, the proximal points, $z$ and $\nabla f(z)$. All states and proximal inputs lie in this span by \eqref{eq:alg}. The proximal minimizers are unchanged by restriction, and the restricted gradient is the orthogonal projection of the original gradient. In particular, its Lipschitz bound is still $L$ and its value at $z$ is unchanged, so the radius in \eqref{eq:rate} is the same.

\begin{corollary}\label{cor:hilbert}
Let $f$ and $g$ satisfy the assumptions of Theorem~\ref{thm} on a real Hilbert space, and suppose $F$ attains its minimum. For standard DRS with $0<\gamma L\le15/7$,
\[
 F(y_N)-\min F=o(1/N).
\]
\end{corollary}
\begin{proof}
Write $\Delta_i=F(y_i)-\min F$ and $p_i=x_i-y_i$. We first show that $\sum_i\Delta_i<\infty$ and $p_i\to0$. Normalize at a minimizer as in Section~\ref{sec:local}. In these coordinates let $a_i=\nabla f(x_i)$; the normalized objective gap is $\gamma\Delta_i$. Smooth interpolation between $x_i$ and the origin gives $f(x_i)\le\ip{a_i}{x_i}-\norm{a_i}^2/(2h)$. Applying the descent inequality from $x_i$ to $y_i$ and the support inequality for $g$ at $y_i$ gives
\[
 \gamma\Delta_i\le\ip{p_i}{y_i}+\tfrac h2\norm{p_i}^2-\frac{\norm{a_i}^2}{2h}.
\]
Substitute $y_i=w_i-a_i-p_i$ and use
$-\ip{p_i}{a_i}-\norm{a_i}^2/(2h)\le (h/2)\norm{p_i}^2$. Since $w_{i+1}=w_i-p_i$, this yields
\[
 \gamma\Delta_i\le\tfrac12(\norm{w_i}^2-\norm{w_{i+1}}^2)+(h-\tfrac12)\norm{p_i}^2.
\]
The composition of the two proximal reflections is nonexpansive, fixes the origin, and sends $w_i$ to $w_i-2p_i$. Consequently $\ip{w_i}{p_i}\ge\norm{p_i}^2$, and $\norm{w_i}^2-\norm{w_{i+1}}^2\ge\norm{p_i}^2$. Summing the last two inequalities proves both assertions.

We return to the original coordinates. Summability gives an iterate with a small objective gap in the middle of the run. Using its output as the comparator for the remaining iterations gives a bound on the final gap. Choose $m$ to minimize $\Delta_i$ over $\lceil N/2\rceil\le i\le\lfloor3N/4\rfloor$. The length of this interval is proportional to $N$, so $N\Delta_m\to0$ by summability. Starting at $w_{m+1}$, apply \eqref{eq:rate} to the remaining $N-m$ iterations with comparator $y_m$. The proximal optimality condition and state update give $w_{m+1}=y_m+\gamma\nabla f(x_m)$, so $\norm{w_{m+1}-U(y_m)}\le h\norm{p_m}$. Thus for all sufficiently large $N$,
\[
 N\Delta_N\le N\Delta_m+\frac{Nh^2\norm{p_m}^2}{4\gamma(N-m)}\longrightarrow0.
\]
\end{proof}

This extends the stepsize range of the last-output objective estimate in Davis and Yin \cite[Theorem~3.2 and Remark~3.1]{DY}. The little-$o$ rate holds on each fixed instance, whereas the worst-case example varies with $N$.

\appendix
\section{The final two steps}\label{app:two}
The estimate needed to start the induction with two iterations remaining is
\[
 F(y_2)-F(z)\le\frac{\norm{w_1-U(z)}^2}{8\gamma}
 ~~(z\in\dom g,~ 0<h\le15/7).
\]
Normalize at $z$ as in Lemma~\ref{base}. We first give the certificate at $h=2$, then keep its weights and vary the smoothness bound in \eqref{eq:interp}.
Write $a_i=\nabla f(x_i)$, $p_i=x_i-y_i$ and $b_i=p_i-a_i\in\partial g(y_i)$
for $i=1,2$, and let $c=\nabla f(y_2)$.

Index the smooth samples by $(X_0,X_1,X_2,X_3)=(0,x_1,x_2,y_2)$ and
the nonsmooth samples by $(Y_0,Y_1,Y_2)=(0,y_1,y_2)$. Set
$I^f_{ij}=I_2(X_i,X_j)$ and $I^g_{ij}=g(Y_i)-g(Y_j)-\ip{b_j}{Y_i-Y_j}$
for $j\in\{1,2\}$ in the latter expression. Consider the nonnegative sum
\begin{align*}
 S={}&\tfrac16 I^f_{01}+\tfrac56 I^f_{02}+\tfrac13 I^f_{03}
      +\tfrac12 I^f_{12}+\tfrac13 I^f_{20}+\tfrac13 I^f_{21}+\tfrac23 I^f_{23}\\
     &+\tfrac29 I^g_{01}+\tfrac79 I^g_{02}+\tfrac59 I^g_{12}+\tfrac13 I^g_{21}.
\end{align*}
The coefficients of the smooth function values in this sum are
$(1,0,0,-1)$ in the order of the $X_i$, and those of the nonsmooth values are
$(1,0,-1)$ in the order of the $Y_i$. Thus the function-value part of $S$
is $-F(y_2)$, and $Q=144(\norm{w_1}^2/8-F(y_2)-S)$ is a quadratic form.

To exhibit its sign, put $W=w_1-4p_2$, $d=p_1-p_2$ and $e=a_1-a_2$.
Both $W$ and $d$ vanish on the two-step absolute-value example.
Using $w_2=w_1-p_1$, $x_i=w_i-a_i$ and $y_i=x_i-p_i$, collect the terms
in $c$, then the terms in $W$ and $d$. This gives
\begin{align*}
 Q={}&36\norm c^2+48\ip{c}{d-W}+16\norm{d-W}^2\\
    &+2\norm W^2+8\ip W e+16\norm d^2+32\ip d{a_2}\\
    &+26\norm e^2+2\norm{a_1}^2+70\norm{a_2}^2 .
\end{align*}
The first line equals $4\norm{3c+2d-2W}^2$. Completing the squares
in $W$ and $d$ on the second line gives
\begin{align*}
 Q={}&4\norm{3c+2d-2W}^2+2\norm{W+2e}^2+16\norm{d+a_2}^2\\
    &+18\norm e^2+2\norm{a_1}^2+54\norm{a_2}^2\ge0 .
\end{align*}
For $h\le2$, both $S$ and $Q$ are nonnegative, which gives the stated bound after undoing the normalization.

To extend the range, put $H=15/7$ and replace $I_2$ by $I_H$ with the same weights. The new sum is nonnegative for every $h\le H$. Its remainder is $Q_H=Q-(36-72/H)G$, where $G$ is the sum of the squared gradient differences with the seven smooth weights above. With $t=c-2a_2/3$, expansion gives
\[
 G=\norm t^2+\tfrac56\norm e^2+\tfrac16\norm{a_1}^2+\tfrac{25}{18}\norm{a_2}^2 .
\]
The three vectors in the first three squares of $Q$, taken with coefficients $1,2,-2$, sum to $3t+4e$. Since $1/4+4/2+4/16=5/2$, Cauchy--Schwarz bounds those squares below by $(2/5)\norm{3t+4e}^2$. Subtracting $(36-72/H)G=(12/5)G$ and completing the square in $t$ gives
\[
 Q_H\ge\tfrac65\norm{t+4e}^2+\tfrac{16}{5}\norm e^2+
             \tfrac85\norm{a_1}^2+\tfrac{152}{3}\norm{a_2}^2 .
\]
Adding back the interpolation inequalities proves the bound through $H$. If $Q_H=0$, then $a_1=a_2=c=0$, so $G=0$ and $Q=0$. The original squares now give $W=d=0$, as used in Corollary~\ref{cor:geometry}.

\section{Positive definiteness in the relaxed comparison}\label{app:minors}
For the matrix $M$ in \eqref{eq:relmatrix}, recall that $J=2t\ge2$, $q=J+2\lambda$ and $15/16\le\lambda\le25/16$. Put $s=J-2$. The three leading principal minors are respectively
\[
 \frac{\lambda}{q}P_1,~~
 \frac{J\lambda^2}{11(J+\lambda)^2q}P_2,~~
 \frac{J^2\lambda}{121(J+\lambda)^2q}P_3,
\]
where expansion in $s$ gives
\begin{align*}
 P_1={}&-2\lambda^2+2\lambda+2+(2-\lambda)s,\\
 P_2={}&-24\lambda^3+9\lambda^2+72\lambda-40+(-36\lambda^2+46\lambda+28)s+(24-12\lambda)s^2,\\
 P_3={}&-144\lambda^4-366\lambda^3+782\lambda^2+1020\lambda-1228\\
       &+(-216\lambda^3-288\lambda^2+1105\lambda-38)s+(288-72\lambda^2)s^2 .
\end{align*}
Each coefficient of $s^j$ is concave in $\lambda$ on $[15/16,25/16]$. For instance, the second derivative of the constant term of $P_3$ is $-4(432\lambda^2+549\lambda-391)<0$ there. The minimum of each coefficient is therefore attained at an endpoint. Substitution of the two endpoints bounds every displayed coefficient of $P_1$, $P_2$ and $P_3$ below by $31/128$, $1495/512$ and $11237/4096$, respectively. All three minors are positive. Sylvester's criterion gives $M\succ0$. At $s=0$, $\lambda=14/16,26/16$ give $P_3=-8497/128,-5129/64$, respectively.

\section*{Statements and declarations}
\paragraph{Data availability.} The results are analytical. No datasets were generated or analyzed.
\paragraph{Use of artificial intelligence.} 
The post-trained personal AI model ZZX was used to develop parts of the mathematical constructions and proofs. ChatGPT Astra was used to check the correctness and a first-round simulated review. The authors take responsibility for the manuscript.

\end{document}